\documentclass[11pt,reqno]{amsart}
\usepackage[hmargin=1in,vmargin=0.94in]{geometry}
\usepackage{amsmath,amssymb,mathtools,microtype}
\usepackage{tikz}
\usetikzlibrary{arrows.meta,calc}
\usepackage[hidelinks]{hyperref}
\hypersetup{pdftitle={A characterization of the Euclidean ball by the surface areas of its central sections},pdfauthor={Dmitry Ryabogin, Kateryna Tatarko, Vladyslav Yaskin and Artem Zvavitch}}
\newcommand{\R}{\mathbb R}
\newcommand{\Gr}{\operatorname{Gr}}\newcommand{\vol}{\operatorname{vol}}
\newtheorem{theorem}{Theorem}\newtheorem{lemma}[theorem]{Lemma}\newtheorem{corollary}[theorem]{Corollary}
\theoremstyle{remark}

\numberwithin{equation}{section}
\title[Surface areas of central sections]{A characterization of the Euclidean ball by the surface areas of its central sections}
\author{Dmitry Ryabogin}\address{Department of Mathematical Sciences, Kent State University, Kent, OH 44242, USA}
\author{Kateryna Tatarko}\address{Department of Pure Mathematics, University of Waterloo, Waterloo, Ontario N2L 3G1, Canada}
\author{Vladyslav Yaskin}\address{Department of Mathematical and Statistical Sciences, University of Alberta, Edmonton, Alberta T6G 2G1, Canada}
\author{Artem Zvavitch}\address{Department of Mathematical Sciences, Kent State University, Kent, OH 44242, USA}
\thanks{D.R. and A.Z. were supported in part by the U.S. National Science Foundation under Grants DMS-2247771 and DMS-2604412. K.T. and V.Y. were supported in part by NSERC}

\thanks{Part of this work was carried out while the authors were participating in the Oberwolfach Research Fellows program. They gratefully acknowledge the institute's support and hospitality.}
\subjclass[2020]{Primary 52A20, 52A38; Secondary 52A40, 44A12}
\keywords{Central sections, surface area, geometric tomography, spherical Radon transform, cosine transform}
\date{}
\begin{document}
\begin{abstract}
Let $K$ be an origin-symmetric convex body in $\R^n$, and fix $2\le k\le n-1$. We prove that if the surface areas of all central $k$-dimensional sections of $K$ are equal, then $K$ is a Euclidean ball. This answers a question posed in the book  ``Geometric Tomography" by R.~J.~Gardner.
\end{abstract}
\maketitle

\section{Introduction}
Let $K$ be an origin-symmetric convex body in $\R^n$ . Suppose that all central hyperplane sections of $K$ have the same surface area. Must $K$ be a Euclidean ball? We give an affirmative answer in every dimension $n\ge3$.

We write $B_2^n$ for the Euclidean unit ball and 
$S^{n-1}=\partial B_2^n$. For a set $A$, we denote by $|A|$
its Hausdorff measure of the appropriate dimension, which will
always be clear from the context. For a body $L$ in a linear
subspace $H$, we denote by $\partial_H L$ its boundary relative
to $H$. Our main result is the following.
\begin{theorem}\label{thm:main}
Let $K$ be an origin-symmetric convex body in $\R^n$, $n\ge3$, and let $r>0$. If
$$
|\partial_H(K\cap H)|=|S^{n-2}|\,r^{n-2}
$$
for every linear hyperplane $H$,
then $K=rB_2^n$.
\end{theorem}
 The same conclusion holds for sections of any fixed dimension $2\le k\le n-1$. Indeed, in a $(k+1)$-dimensional subspace these sections are hyperplane sections, and thus all  $(k+1)$-dimensional sections are balls of the same radius. 
 Thus  we obtain the following.\begin{corollary}\label{cor:allk}
Let $2\le k\le n-1$, let $r>0$, and let $K$ be an origin-symmetric convex body in $\R^n$. If $$|\partial_E(K\cap E)|=|S^{k-1}|r^{k-1}$$ for every $k$-dimensional linear subspace $E$, then $K=rB_2^n$.
\end{corollary}

Theorem \ref{thm:main} gives a complete answer to the following question posed in  \cite[Problem~7.6, p.~289]{Ga}: {\it Let $K$ and $L$  be two origin-symmetric convex bodies in $\R^n$, $n\ge3$, and let 
\begin{equation}\label{vot1}
 |\partial_H(K\cap H)|=|\partial_H(L\cap H)|
\end{equation}
for every linear hyperplane $H$, is $K=L$?
}

Despite the fact that this problem was posed for two  bodies,
the  assumptions of Theorem \ref{thm:main} are essential.  
In our companion manuscript
\cite[Theorems~1--3]{RTYZexamples}, we give the following three counterexamples in
every dimension $n\ge3$.
\begin{enumerate}
\item[\rm (i)] There exist two non-congruent origin-symmetric convex bodies $K$ and $L$ satisfying (\ref{vot1}).
\item[\rm (ii)]
There exists a nonconvex
origin-symmetric star body of revolution $K$ satisfying (\ref{vot1}) with $L=B_2^n$.
\item[\rm (iii)] There exists a non-symmetric convex body $K$ which is a body of revolution containing the origin in its interior and satisfying (\ref{vot1}) with $L=B_2^n$.

\end{enumerate}

\subsection*{Background}
It is useful to recall first what happens for the \emph{volumes} of sections. If $\rho_K$ is the radial function of $K$, then polar coordinates give
$$
|K\cap u^\perp|
 =\frac{1}{n-1}\int_{S^{n-1}\cap u^\perp}\rho_K(\xi)^{n-1}\,d\xi.
$$
 The right-hand side is a multiple of the spherical Radon transform of $\rho_K^{n-1}$. Since this transform is injective on even functions, the volumes of the central hyperplane sections of an origin-symmetric body \(K\) uniquely determine \(\rho_K\) and hence \(K\) itself (see \cite[Theorem~7.2.3 and Note~7.4]{Ga}). The same argument cannot be applied directly for the surface area of sections since the integrand in their integral representation in terms of the radial function depends on the choice of a hyperplane.

Howard, Nazarov, Ryabogin and Zvavitch obtained a positive result for origin-symmetric $C^1$ star bodies of revolution in the three-dimensional perimeter problem \cite{HNRZ}.  Yaskin  proved uniqueness for two origin-symmetric convex polytopes under the condition that  the boundary areas of all corresponding central sections of any fixed dimension $2\le k\le n-1$ coincide \cite{Ya}.
Without origin symmetry, non-uniqueness for general section data is
known from work of Ryabogin and Yaskin \cite[Theorem~2.4]{RY}. We refer the reader to \cite[Problem~7.6, p.~289]{Ga}, \cite[Introduction, Conjecture~2]{Ru}, \cite{HRRZ}, \cite[entry for Problem~7.6]{GaU}, 
and \cite[Introduction, Problem~8]{Ru}, for other works related to the problem.

\subsection*{Outline of the proof}
By homogeneity, we may assume that $r=1$. Our goal is to
show that every central planar section of $K$ is the unit disk.

Let $\mathcal I$ be the set of pairs $(E,u)$, where $E$ is
a two-dimensional linear subspace of $\R^n$ and $u\in S(E)=S^{n-1}\cap E$,
and let $\nu$ be the invariant probability measure on
$\mathcal I$. Put
\[
X(E,u)=h_{K\cap E}(u)^{n-2},
\]
where $h_{K\cap E}$ is the support function of the planar
section $K\cap E$.

The main idea is to use the prescribed surface areas of the
hyperplane sections of $K$ to show that
\[
\int_{\mathcal I}X\,d\nu=1
\qquad\text{and}\qquad
\int_{\mathcal I}X^2\,d\nu\leq1.
\]
Together, these two estimates imply that
\begin{equation}\label{intro:target}
	\int_{\mathcal I}(X-1)^2\,d\nu=0.
\end{equation}
It then follows by continuity that every central planar
section of $K$ is the unit disk, and hence $K=B_2^n$.

The first moment of $X$ is relatively easy to determine.
In Section~\ref{sec:geometry}, we use Cauchy's projection
formula to express the normalized surface area of $K\cap H$
as the average of $X(E,u)$ over all pairs $(E,u)$ with
$E\subset H$. This is a special case of a rotational integral
formula from stereology. By hypothesis, this average is one
for every hyperplane $H$. Averaging over $H$, we obtain
the desired identity for the first moment of $X$.

Estimating the second moment of $X$ requires more work. This is done in Sections \ref{sec:square}. We pass to the space $\mathcal V$ of ordered orthonormal
pairs $(u,v)$ in $\R^n$, equipped with its invariant
probability measure $\mu$. By expressing the moments of
the support function of a planar convex body in terms of
its radial function and its derivative, we construct a
function $F_{n-2}$ on $\mathcal V$ with the following
property. For almost every plane $E$, the average of
$F_{n-2}$ over the orthonormal pairs in $E$ equals the
average of $X(E,u)$ over $u\in S(E)$. Consequently,
$F_{n-2}$ has the average one on $\mathcal V$ and also on the space of orthonormal pairs in almost every hyperplane.

The key identity, proved in Section~\ref{sec:square}, is
\[
\int_{\mathcal I}X^2\,d\nu=J(F_{n-2}),
\]
where
\[
J(f)=\int_{\mathcal V}f^2\,d\mu
-\frac{1}{n-2}\int_{\mathcal V}|\nabla_v f|^2\,d\mu
\]
and $\nabla_v$ denotes the spherical gradient on
$S(u^\perp)$ with $u$ fixed. Since both $X$ and $F_{n-2}$
have average one, it follows that
\[
\int_{\mathcal I}(X-1)^2\,d\nu=J(F_{n-2}-1).
\]
Thus, it remains to show that $J(F_{n-2}-1)\leq0$.

To this end, we establish a Poincar\'e-type inequality
for functions on $\mathcal V$ (Lemma~\ref{lem:frame}).
It asserts that, under suitable regularity assumptions,
$J(f)\leq0$ whenever $f(-u,-v)=f(u,v)$ and the average
of $f$ over the orthonormal pairs in almost every hyperplane
is zero. The main difficulty is that the usual spherical
Poincar\'e inequality involves averages over $v$ with $u$
fixed, whereas our hypothesis concerns averages over
orthonormal pairs in hyperplanes. We use the spherical
Radon transform and the cosine transform to relate these
two types of averages.

Finally, the origin symmetry of $K$ implies that
$F_{n-2}(-u,-v)=F_{n-2}(u,v)$ almost everywhere.
Applying Lemma~\ref{lem:frame} to $f=F_{n-2}-1$, we obtain
\[
0\leq\int_{\mathcal I}(X-1)^2\,d\nu
=J(F_{n-2}-1)\leq0,
\]
which proves \eqref{intro:target}.

\section{Two formulas for central planar sections}\label{sec:geometry}
\subsection{Sectional support functions and the measures of integration}
A convex body is a compact convex set with nonempty interior. $K$ is origin symmetric if  $K=-K$. For a Euclidean space $W$, write $S(W)$ for its unit sphere and $\Gr_j(W)$ for the Grassmannian of its $j$-dimensional linear subspaces. We denote by $d\sigma$ the orthogonally invariant probability measure on each sphere. The sphere appearing under the integral  specifies which measure is meant. Similarly, we denote by $dE$ or $dH$ the invariant probability measure on a Grassmannian, depending on the variable of integration.

Let $K$ be a convex body containing the origin in its interior. The radial and support functions of $K$ are given by
\[
 \rho_K(u)=\max\{t\ge0:tu\in K\},\qquad h_K(u)=\max_{x\in K}\langle x,u\rangle, \qquad u\in S^{n-1}.
\]
 The restriction of $\rho_K$ to $S(E)$ is the radial function of $K\cap E$. However, the restriction of $h_K$ to $S(E)$  is generally not  the support function of $K\cap E$, which we denote by $h_{K\cap E}$.

We denote by $\mathcal V(W)$ the set of ordered orthonormal pairs in $W$, that is,
\[
 \mathcal V(W)=\{(u,v)\in S(W)\times S(W):\langle u,v\rangle=0\},\]
and by $d\mu_W$ its orthogonally invariant probability measure.  When $W=\R^n$, we simply write $\mathcal V$ and $d\mu$. The following two ways of evaluating the same integral will be used repeatedly. For an integrable function $f$,
\begin{align}
 \int_{\mathcal V(W)} f(u,v)\,d\mu_W(u,v)
 &=\int_{S(W)}\int_{S(W\cap u^\perp)}
           f(u,v)\,d\sigma(v)\,d\sigma(u)\notag\\
 &=\int_{\Gr_2(W)}\int_{\mathcal V(E)}
           f(u,v)\,d\mu_E(u,v)\,dE.\label{frame:disintegration}
\end{align}
Both identities, as well as the interchange of $u$ and $v$,
follow from the uniqueness of the orthogonally invariant
probability measure on $\mathcal V(W)$,
see \cite[Theorem~13.1.5]{SW}.

We denote by $\mathcal I$ the following set of pairs
\[
 \mathcal I=\{(E,u): E\in\Gr_2(\R^n),\ u\in S(E)\}.
\]
Its invariant probability measure $d\nu$ is given by
\begin{equation}\label{flag:disintegration}
 \int_{\mathcal I} q(E,u)\,d\nu(E,u)
 =\int_{\Gr_2(\R^n)}\int_{S(E)}q(E,u)\,d\sigma(u)\,dE
\end{equation}
for each integrable $q$.

\subsection{Moments of the support function of a planar section}
Let $A$ be a planar convex body containing the origin in its interior. Put $e_\theta=(\cos\theta,\sin\theta)$ and write $\rho_A(\theta)=\rho_A(e_\theta)$. Let $x(\theta)=\rho_A(\theta)e_\theta$ for $\theta \in [0, 2\pi)$

Fix $\varphi \in [0, 2\pi)$. The orthogonal projection of
$x(\theta)$ onto the line $\mathbb{R}e_\varphi$ is
$q_\varphi(\theta)e_\varphi$, where
\[
q_\varphi(\theta)=\langle x(\theta),e_\varphi\rangle
=\rho_A(\theta)\cos(\theta-\varphi).
\]
Put $\alpha=\varphi-\pi/2$, $\beta=\varphi+\pi/2$, and
$h=h_A(e_\varphi)$. Then $q_\varphi$ is positive on
$(\alpha,\beta)$ and vanishes at both endpoints. Choose
$\theta_0\in(\alpha,\beta)$ such that $q_\varphi(\theta_0)=h$.

By convexity, for every $0<z<h$, the line
$\langle x,e_\varphi\rangle=z$ intersects $\partial A$ at
exactly two points. Hence $q_\varphi$ takes each value
$z\in(0,h)$ exactly twice, once on each side of $\theta_0$.
Therefore, $q_\varphi$
is nondecreasing on $[\alpha,\theta_0]$ and nonincreasing on
$[\theta_0,\beta]$. 
Since $q_\varphi$ is Lipschitz, for $a\geq 1$, we have
\begin{equation}\label{weighted:area}
	\int_\alpha^\beta aq_\varphi^{a-1}|q_\varphi'|\,d\theta
	=\int_\alpha^{\theta_0}(q_\varphi^a)'\,d\theta
	-\int_{\theta_0}^\beta(q_\varphi^a)'\,d\theta
	=2h_A(e_\varphi)^a.
\end{equation}

For almost every $\theta$, the radial function $\rho_A$ is
differentiable. Putting $t=\rho_A'(\theta)/\rho_A(\theta)$
and $\delta=\theta-\varphi$, we have
\[
q_\varphi=\rho_A\cos\delta,\qquad
q_\varphi'=\rho_A(t\cos\delta-\sin\delta).
\]
Integrating \eqref{weighted:area} with respect to $\varphi$
and interchanging the order of integration, we obtain
\begin{equation}\label{planar:basic}
 \int_0^{2\pi} h_A(e_\varphi)^a\,\frac{d\varphi}{2\pi}
 =\int_0^{2\pi}\rho_A(\theta)^a b_a\!\left(\frac{\rho_A'(\theta)}{\rho_A(\theta)}\right)\frac{d\theta}{2\pi},
\end{equation}
where
\begin{equation}\label{b:definition}
 b_a(t)=\frac a2\int_{-\pi/2}^{\pi/2}|t\cos\delta-\sin\delta|\cos^{a-1}\!\delta\,d\delta=\frac a2\int_{\R}|t-y|(1+y^2)^{-a/2-1}\,dy.
\end{equation}
Indeed, the integrand in the left-hand side of \eqref{weighted:area} is nonnegative, so Tonelli's theorem permits the interchange of the $\varphi$ and $\theta$ integrals.  The substitution $y=\tan\delta$ gives the last integral. It is finite and even in $t$, and direct integration gives $b_a(0)=1$. We note that for positive integers $a$ the radial representation of these planar moments was previously obtained by Th\'orisd\'ottir and Kiderlen \cite[Proposition~12, equation~(5.6)]{TK}.

\subsection{Surface area in terms of the support functions of planar sections}
The following identity is the planar-section  case of a rotational integral formula of Auneau and Vedel Jensen \cite[Proposition~1]{AJ}, see also \cite[equation~(3.8)]{TK}. For completeness we   include a proof here. In stereology, the associated flower-area construction goes back to Cruz-Orive \cite{CO05,CO11}. For the notion of a flower in convex geometry see Milman, Milman and Rotem \cite{MMR}. Other forms and applications of these rotational formulas appear in \cite{GCN,DJ,JR}.
\begin{lemma}\label{lem:projection}
Let $d\ge 2$ and let $C$ be a convex body in $\R^d$
containing the origin in its interior. Then
\begin{equation}\label{boundary:formula}
 \frac{|\partial C|}{|S^{d-1}|}
 =\int_{\Gr_2(\R^d)}\int_{S(E)}
 h_{C\cap E}(u)^{d-1}\,d\sigma(u)\,dE.
\end{equation}
\end{lemma}

\begin{figure}[htbp]
\centering
\begin{tikzpicture}[scale=1.15,>=Latex,
                    every node/.style={font=\small}]
\pgfmathsetmacro{\hh}{sqrt(34)/4}
\pgfmathsetmacro{\ss}{15/(2*sqrt(34))}
\pgfmathsetmacro{\rr}{sqrt(8/17)}
\coordinate (O) at (0,0);
\coordinate (X) at (\hh,\ss);
\coordinate (Q) at (\hh,0);
\coordinate (R) at (\rr,0);
\draw[fill=gray!7,draw=black,line width=.65pt,rotate=45]
 (0,0) ellipse[x radius=2,y radius=.5];
\draw[->,gray!65] (-1.65,0)--(2.65,0) node[right] {$u$};
\draw[->,gray!65] (0,-1.6)--(0,1.95) node[above] {$v$};
\draw[gray!70,dashed] (\hh,-.25)--(\hh,1.75);
\draw[->,blue!65!black,line width=.9pt] (X)--(Q);
\draw[blue!65!black,line width=.8pt] (O)--(Q);
\draw[gray!60] (R)--(.77,-.55);
\draw[blue!65!black,thin] (Q)--(2.18,-.55);
\fill (O) circle[radius=.025] node[below left=2pt] {$0$};
\fill (R) circle[radius=.025];
\fill[blue!65!black] (Q) circle[radius=.025];
\fill (X) circle[radius=.025];
\node at (.77,-.74) {$\rho_{C}(u)u$};
\node[blue!65!black] at (2.18,-.74) {$h_{C\cap E}(u)u$};
\node[anchor=west] at (1.72,1.40) {$x=h_{C\cap E}(u)u+\lambda v$};
\draw[thin] (X)--(1.65,1.40);
\node at (-1.25,.62) {$C\cap E$};
\draw[thin] (-.83,.56)--(-.28,.35);
\node[anchor=west] at (-1.6,-1.72)
 {$E=\operatorname{span}(u,v)$};
\end{tikzpicture}
\caption{Illustration of $\rho_{P_{v^\perp}C}(u)=h_{C\cap E}(u).$}\label{fig:fiber}
\end{figure}
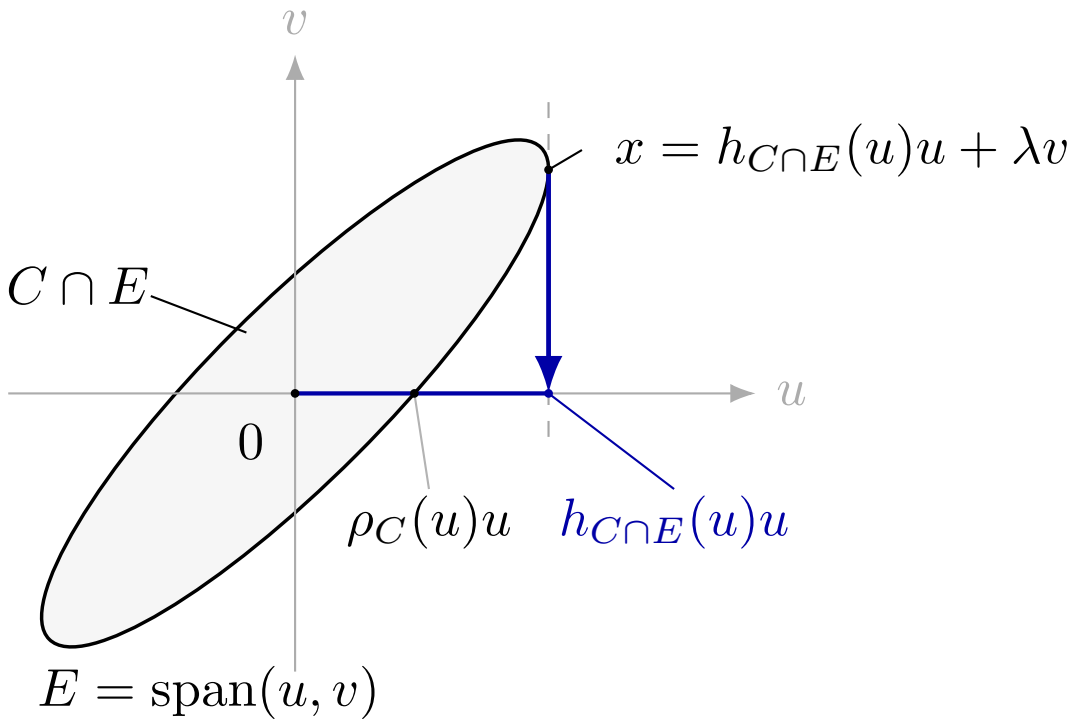

\begin{proof}
Fix $v\in S^{d-1}$ and let $P_{v^\perp}C$ be the
orthogonal projection of $C$ onto $v^\perp$.
For $u\in S(v^\perp)$ put $E=\operatorname{span}(u,v)$.
Observe that
\begin{equation}\label{shadow:support}
 \rho_{P_{v^\perp}C}(u)=h_{C\cap E}(u).
\end{equation}
To see this, note that  $tu\in P_{v^\perp}C$ if and only if
$tu+\lambda v\in C$ for some $\lambda\in\R$.
Since $tu+\lambda v\in E$ and
$\langle tu+\lambda v,u\rangle=t$, taking the largest
possible value of $t$ gives \eqref{shadow:support},
see Figure~\ref{fig:fiber}.

Applying Cauchy's surface
area formula (see \cite[p.~301, formula~(5.73)]{Sch}) and 
using polar coordinates in $v^\perp$ and
\eqref{shadow:support}, we get
\begin{align*}
 \frac{|\partial C|}{|S^{d-1}|}
 &=\int_{S^{d-1}}
 \frac{\vol_{d-1}(P_{v^\perp}C)}{|B_2^{d-1}|}
 \,d\sigma(v)\\
 &=\int_{S^{d-1}}\int_{S(v^\perp)}
 \rho_{P_{v^\perp}C}(u)^{d-1}
 \,d\sigma(u)\,d\sigma(v)\\
 &=\int_{S^{d-1}}\int_{S(v^\perp)}
 h_{C\cap\operatorname{span}(u,v)}(u)^{d-1}
 \,d\sigma(u)\,d\sigma(v)\\
 &=\int_{\Gr_2(\R^d)}\int_{S(E)}
 h_{C\cap E}(u)^{d-1}\,d\sigma(u)\,dE,
\end{align*}
where in the last equality we used
\eqref{frame:disintegration}. Indeed, once the plane
$E=\operatorname{span}(u,v)$ and the vector $u\in S(E)$
are fixed, the integrand is independent of the choice
of $v$.
\end{proof}

\subsection{From the measured hyperplane sections to a support moment}
Return to $K\subset\R^n$. For an integrable function $f$ on $\mathcal V$,  we define its averages over the ordered pairs in a  two-dimensional plane $E$ and in a hyperplane $H$ as
\[
 If(E)=\int_{\mathcal V(E)} f(u,v)\,d\mu_E(u,v),\qquad
 Tf(H)=\int_{\mathcal V(H)} f(u,v)\,d\mu_H(u,v).
\]
By invariant integration and Fubini, these formulas define $If$ for almost every $E\in\Gr_2(\R^n)$ and $Tf$ for almost every $H\in\Gr_{n-1}(\R^n)$. For $a\ge1$ and almost every $u$, define
\begin{equation}\label{fa:def}
 F_a(u,v)=\rho_K(u)^a b_a\!\left(\left\langle\frac{\nabla\rho_K(u)}{\rho_K(u)},v\right\rangle\right),
\end{equation}
where $b_a$ is given in \eqref{b:definition}. We claim that \eqref{planar:basic} gives
\begin{equation}\label{I:moment}
 IF_a(E)=\int_{S(E)}h_{K\cap E}(u)^a\,d\sigma(u)\qquad\text{for almost every }E.
\end{equation}
To see this, let $N\subset S^{n-1}$ be the set of points at which $\rho_K$ is not differentiable. Since the iterated integration over $E\in\Gr_2(\R^n)$ and
$u\in S(E)$ defines a rotation-invariant probability measure
on $S^{n-1}$, we have
\[
 \int_{\Gr_2(\R^n)}\int_{S(E)}{\bf1}_N(u)\,d\sigma(u)\,dE
 =\int_{S^{n-1}}{\bf1}_N(u)\,d\sigma(u)=0,
\]
where ${\bf1}_N$ is the indicator function of $N$.

Thus, for almost every $E\in\Gr_2(\R^n)$, the set
$N\cap S(E)$ has measure zero in $S(E)$. Fix such a plane $E$
and let $u(\theta)$, $0\le\theta < 2\pi$, be a unit-speed
parametrization of $S(E)$. Put $v(\theta)=u'(\theta)$ and
\[
r(\theta)=\rho_{K\cap E}(u(\theta))=\rho_K(u(\theta)).
\]
Since $\rho_K$ is differentiable at $u(\theta)$ for almost
every $\theta$, the chain rule gives
\[
r'(\theta)=\langle\nabla\rho_K(u(\theta)),v(\theta)\rangle
\]
for almost every $\theta$.

For each $u(\theta)$, the two unit vectors in $E$ orthogonal
to $u(\theta)$ are $v(\theta)$ and $-v(\theta)$. Since $b_a$
is even, both give the same value of $F_a$. Hence, by
\eqref{frame:disintegration} applied with $W=E$,
\begin{equation*}
	IF_a(E)
	=\int_0^{2\pi}F_a(u(\theta),v(\theta))
	\,\frac{d\theta}{2\pi}
	=\int_0^{2\pi}r(\theta)^a
	b_a\!\left(\frac{r'(\theta)}{r(\theta)}\right)
	\frac{d\theta}{2\pi}
	=\int_{S(E)}h_{K\cap E}(u)^a\,d\sigma(u),
\end{equation*}
where the last equality follows from \eqref{planar:basic}
applied to $A=K\cap E$. This proves \eqref{I:moment}.

Applying \eqref{frame:disintegration} with $W=H$, we obtain,
for almost every hyperplane $H$,
\[
Tf(H)=\int_{\Gr_2(H)} If(E)\,dE.
\]
To justify the use of \eqref{I:moment} in this integral when
$f=F_a$, let $\mathcal N\subset\Gr_2(\R^n)$ be the null set
of exceptional planes in \eqref{I:moment}. Since the iterated
integration over $H\in\Gr_{n-1}(\R^n)$ and $E\in\Gr_2(H)$
defines a rotation-invariant probability measure on
$\Gr_2(\R^n)$, we have
\[
\int_{\Gr_{n-1}(\R^n)}\int_{\Gr_2(H)}
\mathbf{1}_{\mathcal N}(E)\,dE\,dH
=\int_{\Gr_2(\R^n)}\mathbf{1}_{\mathcal N}(E)\,dE=0.
\]
Hence, for almost every hyperplane $H$, \eqref{I:moment}
holds for almost every $E\in\Gr_2(H)$.

Take $a=n-2$ in \eqref{I:moment} and apply Lemma~\ref{lem:projection} to $C=K\cap H$ in $H$ with $d = n-1$. For almost every $H$,
\begin{equation}\label{T:area}
 TF_{n-2}(H)=\int_{\Gr_2(H)}\int_{S(E)}h_{K\cap E}(u)^{n-2}\,d\sigma(u)\,dE
      =\frac{|\partial_H(K\cap H)|}{|S^{n-2}|}.
\end{equation}
Under the normalization $r=1$, the hypothesis of Theorem~\ref{thm:main} says that the last quotient is one. Integrating \eqref{T:area} over $H$ yields
\begin{equation}\label{mean:one}
  \int_{\mathcal V}F_{n-2}(u,v)\,d\mu(u,v)
  =\int_{\mathcal I}h_{K\cap E}(u)^{n-2}\,d\nu(E,u)=1.
\end{equation}
Indeed, integrating the pairs in $H$ first and then integrating over $H$ gives the invariant probability measure on $\mathcal V$. On the right, integrating $E$ in $H$ first and then integrating over $H$ gives the invariant probability measure $dE$ on $\Gr_2(\R^n)$, after which \eqref{flag:disintegration} gives $d\nu$. This establishes the first of the two moment identities needed
to prove \eqref{intro:target}.

\section{The second moment of $h_{K\cap E}(u)^{n-2}$}\label{sec:square}

To obtain the second moment of $h_{K\cap E}(u)^{n-2}$, we compare
the expressions in \eqref{I:moment} corresponding to the exponents
$n-2$ and $2(n-2)$. More generally, we claim that for every $a\ge1$,
\begin{equation}\label{square:identity}
	\int_{\mathcal I} h_{K\cap E}(u)^{2a}\,d\nu(E,u)
	=\int_{\mathcal V}F_a^2\,d\mu
	-\frac{1}{n-2}\int_{\mathcal V}|\nabla_v F_a|^2\,d\mu
	=J(F_a).
\end{equation}
By \eqref{I:moment} and \eqref{frame:disintegration}, the
left-hand side of \eqref{square:identity} equals
$\int_{\mathcal V}F_{2a}\,d\mu$. 
Thus, to obtain \eqref{square:identity}, we need to show that
	$$
	\int_{\mathcal V} \left(F_a^2 - F_{2a}\right)\,d\mu = \frac{1}{n-2}\int_{\mathcal V}|\nabla_v F_a|^2\,d\mu.
	$$
	Using \eqref{fa:def}, we have that
	$$
	F_a^2 - F_{2a} = \rho_K^{2a} \left(b_a^2 - b_{2a}\right).
	$$
	Therefore, we need to compare $b_{2a}$ and $b_a^2$.

 \subsection{An identity in one variable}
 Splitting the last integral in \eqref{b:definition} at $y=t$
 and differentiating, we obtain
 \begin{equation}\label{b:derivatives}
 	b_a'(t)=a\int_0^t(1+y^2)^{-a/2-1}\,dy,\qquad
 	b_a''(t)=a(1+t^2)^{-a/2-1}.
 \end{equation}
 In particular, $b_a$ is smooth. We also have
 \begin{equation}\label{b:firstorder}
 	b_a(t)-t b_a'(t)=(1+t^2)^{-a/2}.
 \end{equation}
 Indeed, both sides equal one at $t=0$ and have the same
 derivative, namely $-at(1+t^2)^{-a/2-1}$.

 The key observation is that squaring the right-hand side of
 \eqref{b:firstorder} amounts to replacing $a$ by $2a$, that is
 \[
 \big(b_a(t)-t b_a'(t)\big)^2
 =(1+t^2)^{-a}
 =b_{2a}(t)-t b_{2a}'(t).
 \]
 Put $D(t)=b_a(t)^2-b_{2a}(t)$. Differentiating and completing
 the square, we obtain
 \begin{align*}
 	D(t)-tD'(t)
 	&=b_a(t)^2- b_{2a}(t) - t 
 	\big(2 b_a(t)b_a'(t)- b_{2a}'(t)\big)\\
 	&=\big(b_a(t)-t b_a'(t)\big)^2-t^2 b_a'(t)^2
 	-\big(b_{2a}(t)-t b_{2a}'(t)\big)\\
 	&=-t^2 b_a'(t)^2.
 \end{align*}
 Consequently,
 \[
 \left(\frac{D(t)}{t}\right)'=b_a'(t)^2,\qquad t\ne0.
 \]
 Since $D(0)=D'(0)=0$, we have $D(t)/t\to0$ as $t\to0$.
 Integrating from $0$ to $t$, we conclude that for every
 $t\in\R$,
 \begin{equation}\label{b:doubling}
 	b_a(t)^2-b_{2a}(t)=tQ_a(t),\qquad
 	\text{where}\quad Q_a(t)=\int_0^t b_a'(y)^2\,dy.
 \end{equation}
 
\subsection{Integration by parts on the sphere $S(u^\perp)$.}

Fix a point $u\in S^{n-1}$ at which $\rho_K$ is differentiable
and define
\[
t(v)=\left\langle\frac{\nabla\rho_K(u)}{\rho_K(u)},v\right\rangle,
\qquad v\in S(u^\perp).
\]
In what follows, all derivatives are taken with respect to $v$,
with $u$ fixed. Since $t$ is the restriction of a linear function
to $S(u^\perp)$, we have
\[
\nabla_v t=\frac{\nabla\rho_K(u)}{\rho_K(u)}-tv,
\qquad \Delta_v t=-(n-2)t
\]
where $\nabla_v$ and $\Delta_v$ are the spherical gradient and Laplacian on \(S(u^\perp)\).
The first identity follows by projecting the Euclidean gradient
onto the tangent space to $S(u^\perp)$ at $v$. To verify the
second, let $w$ be a unit tangent vector at $v$ and observe that
\[
\left.\frac{d^2}{d\theta^2}
t(v\cos\theta+w\sin\theta)\right|_{\theta=0}=-t(v).
\]
Summing over an orthonormal basis of the $(n-2)$-dimensional
tangent space gives the desired identity.

Since $Q_a'=(b_a')^2$, the chain rule and integration by parts
on the sphere (see \cite[formula (1.2.4) ]{Groemer}) yield
\begin{align*}
	\int_{S(u^\perp)}|\nabla_v b_a(t)|^2\,d\sigma(v)
	&=\int_{S(u^\perp)}
	\langle\nabla_v Q_a(t),\nabla_v t\rangle\,d\sigma(v)\\
	&=-\int_{S(u^\perp)}Q_a(t)\Delta_v t\,d\sigma(v)
	=(n-2)\int_{S(u^\perp)}tQ_a(t)\,d\sigma(v).
\end{align*}
By \eqref{fa:def} and \eqref{b:doubling}, we have
\[
F_a^2-F_{2a}=\rho_K(u)^{2a}tQ_a(t),
\qquad
\nabla_v F_a=\rho_K(u)^a\nabla_v b_a(t).
\]
Multiplying the preceding integration-by-parts identity by
$\rho_K(u)^{2a}$, we therefore obtain
\[
\int_{S(u^\perp)}(F_a^2-F_{2a})\,d\sigma(v)
=\frac{1}{n-2}
\int_{S(u^\perp)}|\nabla_v F_a|^2\,d\sigma(v).
\]
Integrating in $u$ and using \eqref{frame:disintegration}
gives
\[
\int_{\mathcal V}(F_a^2-F_{2a})\,d\mu
=\frac{1}{n-2}\int_{\mathcal V}|\nabla_v F_a|^2\,d\mu.
\]
Together with \eqref{I:moment} applied with exponent $2a$,
this proves \eqref{square:identity}.

All the integrands above are essentially bounded. Indeed,
$\rho_K$ is bounded above and bounded away from zero, and
$\nabla\rho_K$ is essentially bounded. Consequently, $t$ takes
values in a fixed compact interval on which both $b_a$ and
$b_a'$ are bounded. In particular, for almost every $u$,
the function $F_a(u,\cdot)$ is smooth, and its first derivatives
are bounded uniformly in $u$. This is the regularity needed
in the next section.

\section{An inequality for functions of two orthogonal directions}\label{sec:frameinequality}

Recall that $Tf(H)$ is the average of $f$ over $\mathcal V(H)$.
We denote the average of $f$ in the second variable by
\[
Af(u)=\int_{S(u^\perp)}f(u,v)\,d\sigma(v).
\]
Recall also that
\[
J(f)=\int_{\mathcal V}
\left(f^2-\frac{1}{n-2}|\nabla_v f|^2\right)d\mu.
\]

\begin{lemma}\label{lem:frame}
Let $f$ be a real-valued measurable function of orthonormal pairs such that $f(u,\cdot)$ is continuously differentiable for almost every $u$ and
\[
 \int_{\mathcal V}\left(f^2+|\nabla_v f|^2\right)d\mu<\infty.
\]
Suppose that $Tf=0$ almost everywhere and $Af$ is even. Then $J(f)\leq 0$. In particular, the conclusion holds if $Tf=0$ and $f(-u,-v)=f(u,v)$ almost everywhere.
\end{lemma}

The rest of this section is devoted to the proof of this lemma.
Let $\psi$ be a real-valued function satisfying the regularity
and integrability assumptions of the lemma. For almost every $u$,
the spherical Poincar\'e inequality gives
\begin{align*}
	\int_{S(u^\perp)}|\nabla_v\psi(u,v)|^2\,d\sigma(v)
	&\geq (n-2)\int_{S(u^\perp)}
	\big|\psi(u,v)-A\psi(u)\big|^2\,d\sigma(v)\\
	&=(n-2)\left(\int_{S(u^\perp)}\psi(u,v)^2\,d\sigma(v)
	-(A\psi(u))^2\right).
\end{align*}
Indeed, the eigenvalues of $-\Delta_v$ on the spherical
harmonics of degree $k$ on $S^{n-2}$ are $k(k+n-3)$
(see \cite[formula~(1.2.9)]{Groemer}). In particular, the first
positive eigenvalue is $n-2$. Integrating in $u$ and rearranging,
we obtain
\begin{equation}\label{eq:framepoinc}
	J(\psi)\leq\|A\psi\|_{L^2(S^{n-1})}^2.
\end{equation}

Applying \eqref{eq:framepoinc} to $\psi=f-\varphi$, we see
that it suffices to find functions $\varphi$ for which
$\|A(f-\varphi)\|_2$ is arbitrarily small and
$J(f-\varphi)\geq J(f)$. The natural choice
is to take $\varphi(u,v)=Af(u)$, which gives $A(f-\varphi)=0$. But then
\[
J(f-\varphi)=J(f)-\|Af\|_2^2,
\]
and thus $J(f-\varphi)\leq J(f)$.

We therefore seek a function $\varphi$ that depends both on  $u$ and $v$.

\subsection{A construction of $\varphi$.}
Consider
\begin{equation}\label{def:B}
B(f,\varphi)=\int_{\mathcal V}
\left(f\varphi-\frac{1}{n-2}
\langle\nabla_v f,\nabla_v\varphi\rangle\right)d\mu,
\end{equation}
so that
$$
J(f-\varphi)=J(f)-2B(f,\varphi)+J(\varphi).
$$
Since $Tf=0$ almost everywhere, we have
\[
\int_{S^{n-1}}g(\xi)Tf(\xi^\perp)\,d\sigma(\xi)=0
\]
for every smooth function $g$ on $S^{n-1}$. We therefore seek
 smooth functions $g$ and $\varphi_g$ such that
\[
B(f,\varphi_g)
=\int_{S^{n-1}}g(\xi)Tf(\xi^\perp)\,d\sigma(\xi).
\]
Observe that
\begin{equation}\label{eq:frame-triples}
	\int_{S^{n-1}}g(\xi)Tf(\xi^\perp)\,d\sigma(\xi)
	=
	\int_{\mathcal V}f(u,v)
	\int_{S(u^\perp\cap v^\perp)}g(\xi)\,d\sigma(\xi)\,d\mu(u,v).
\end{equation}
Indeed, both sides represent the integral of $f(u,v)g(\xi)$
with respect to the unique orthogonally invariant probability
measure on the space of ordered orthonormal triples $(u,v,\xi)$.
On the left, we integrate first over orthonormal pairs $(u,v)$
in $\xi^\perp$ and then over $\xi$, whereas on the right,
we integrate first over $\xi\in S(u^\perp\cap v^\perp)$
and then over $(u,v)\in\mathcal V$.

Let $\varphi$ be a smooth function on $\mathcal V$.
Using \eqref{frame:disintegration} and integrating by parts
on $S(u^\perp)$ for almost every $u$, we obtain from
\eqref{def:B} that
\[
B(f,\varphi)=\int_{\mathcal V}f(u,v)
\left(\varphi(u,v)+\frac{1}{n-2}\Delta_v\varphi(u,v)\right)
d\mu(u,v).
\]
  Comparing this formula with \eqref{eq:frame-triples}
suggests solving
\begin{equation}\label{eq:frame-equation}
	\varphi(u,v)+\frac{1}{n-2}\Delta_v\varphi(u,v)
	=\int_{S(u^\perp\cap v^\perp)}g(\xi)\,d\sigma(\xi).
\end{equation}
Averaging both sides of \eqref{eq:frame-equation} over
$v\in S(u^\perp)$, we obtain
\[
A\varphi(u)=Rg(u),\qquad \mbox{ where} \qquad
Rg(u)=\int_{S(u^\perp)}g(\xi)\,d\sigma(\xi).
\]
Indeed, the integral of $\Delta_v\varphi$ over $S(u^\perp)$
vanishes, while the iterated integration over $v\in S(u^\perp)$
and $\xi\in S(u^\perp\cap v^\perp)$ defines the rotation-invariant
probability measure on $S(u^\perp)$.
 
By Jensen's inequality and \eqref{frame:disintegration},
\[
\|Af\|_{L^2(S^{n-1})}^2
\leq \int_{\mathcal V}|f|^2\,d\mu<\infty.
\]
Thus $Af$ belongs to $L^2(S^{n-1})$ and is even by hypothesis.
 In particular, the symmetry condition $f(-u,-v)=f(u,v)$ in the statement suffices, since for almost every $u$,
\[
Af(-u)=\int_{S(u^\perp)}f(-u,-v)\,d\sigma(v)=Af(u).
\]
Smooth even functions are dense in the even subspace of $L^2(S^{n-1})$,
and every smooth even function is the spherical Radon transform of a
smooth even function; see \cite[Theorem C.2.5]{Ga}. Consequently,
\begin{equation}\label{eq:frame-density}
	\inf_{g\in C^\infty(S^{n-1})}\|Af-Rg\|_2=0 .
\end{equation}

We now solve \eqref{eq:frame-equation}. For fixed $u$, let $C_u$
and $R_u$ denote the cosine transform and the spherical Radon
transform on $S(u^\perp)$, respectively, both defined using
invariant probability measures. The identity of Goodey and Weil
\cite[Proposition~2.1]{GW}
takes the following form in our normalization:
$$
\left(\mathrm{Id}+\frac{1}{n-2}\Delta_v\right)C_u h
=c_{n}R_u h,
\qquad \mbox{ where } \qquad
c_{n}=\int_{S^{n-2}}|z_1|\,d\sigma(z).
$$
Applying this identity to the restriction of $g$ to $S(u^\perp)$,
we see that a solution of \eqref{eq:frame-equation} is given by
\begin{equation}\label{eq:frame-correction}
	\varphi_g(u,v)=\frac{1}{c_{n}}
	\int_{S(u^\perp)}|\langle\xi,v\rangle|g(\xi)\,d\sigma(\xi).
\end{equation}
The smoothness of $\varphi_g$ follows from that of $g$. We have proved
\begin{equation}\label{eq:frame-identities}
	A\varphi_g=Rg,\qquad
	B(f,\varphi_g)=\int_{S^{n-1}}g(\xi)Tf(\xi^\perp)\,d\sigma(\xi).
\end{equation}
The second identity holds for every $f$ with the stated regularity
and integrability, independently of the assumptions on $Tf$ and $Af$.

\subsection{The hyperplane average of $\varphi_g$}

We claim that for every hyperplane $H$,
\begin{equation}\label{eq:frame-hyperplane}
	T\varphi_g(H)=\int_{S^{n-1}}g(\xi)\,d\sigma(\xi).
\end{equation}

Fix $H=\eta^\perp$, where $\eta\in S^{n-1}$. By the
definition of $T$, \eqref{eq:frame-correction}, and
Fubini's theorem,
\begin{align*}
	T\varphi_g(H)
	&=\int_{S(H)}\int_{S(H\cap u^\perp)}
	\varphi_g(u,v)\,d\sigma(v)\,d\sigma(u)\\
	&=\frac{1}{c_n}\int_{S(H)}\int_{S(u^\perp)}
	g(\xi)\left(\int_{S(H\cap u^\perp)}
	|\langle\xi,v\rangle|\,d\sigma(v)\right)
	d\sigma(\xi)\,d\sigma(u).
\end{align*}

For each $u\in S(H)$, we have $\eta\in u^\perp$.
We may therefore write
\[
\xi=\eta\cos\theta+\omega\sin\theta,\qquad
0\leq\theta\leq\pi,\quad \omega\in S(H\cap u^\perp).
\]
By the spherical integration formula
\cite[p.~18, equation~(1.5.4)]{DX}, the measure $d\sigma(\xi)$
in these coordinates is proportional to
$\sin^{n-3}\theta\,d\theta\,d\sigma(\omega)$.
Moreover, since $v\perp\eta$,
\[
\int_{S(H\cap u^\perp)}|\langle\xi,v\rangle|\,d\sigma(v)
=\sin\theta
\int_{S(H\cap u^\perp)}|\langle\omega,v\rangle|\,d\sigma(v),
\]
where the last integral depends only on $n$.

The additional factor $\sin\theta$ raises the exponent
of $\sin\theta$ from $n-3$ to $n-2$. Averaging first over
$\omega\in S(H\cap u^\perp)$ and then over $u\in S(H)$
gives the invariant probability measure on $S(H)$
by rotational invariance. Consequently, $T\varphi_g(H)$
is a dimensional constant times
\[
\int_0^\pi\sin^{n-2}\theta
\int_{S(H)}g(\eta\cos\theta+\omega\sin\theta)
\,d\sigma(\omega)\,d\theta.
\]
Applying the same spherical integration formula on $S^{n-1}$,
we conclude that $T\varphi_g(H)$ is proportional to the
spherical average of $g$. Since $\varphi_1=1$, the constant
of proportionality is one, proving \eqref{eq:frame-hyperplane}.

We are now ready to finish the proof. Since $Tf=0$ almost
everywhere, the second identity in \eqref{eq:frame-identities}
gives $B(f,\varphi_g)=0$. Applying this identity with $f$
replaced by $\varphi_g$ and using \eqref{eq:frame-hyperplane},
we obtain
\[
J(\varphi_g)=B(\varphi_g,\varphi_g)=\int_{S^{n-1}}g(\xi)T\varphi_g(\xi^\perp)\,d\sigma(\xi)
=\left(\int_{S^{n-1}}g\,d\sigma\right)^2\geq 0.
\]
Consequently, by \eqref{eq:framepoinc} and
\eqref{eq:frame-identities}, for every smooth $g$,
\[
J(f)\leq J(f)+J(\varphi_g)
=J(f-\varphi_g)
\leq\|A(f-\varphi_g)\|_2^2
=\|Af-Rg\|_2^2.
\]
Taking the infimum over $g$ and using
\eqref{eq:frame-density}, we conclude that $J(f)\leq 0$.
This proves Lemma~\ref{lem:frame}.

\section{Proof of the Main Result}\label{sec:finish}

\begin{proof}[Proof of Theorem~\ref{thm:main}]
	By homogeneity, we may assume that $r=1$. Put $f=F_{n-2}-1$.
	By \eqref{T:area}, we have $Tf=0$ almost everywhere.
	
	Since $K$ is origin-symmetric, $\rho_K$ is even and
	$\nabla\rho_K(-u)=-\nabla\rho_K(u)$ at every point of
	differentiability. Consequently,
	\[
	\left\langle\frac{\nabla\rho_K(-u)}{\rho_K(-u)},-v\right\rangle
	=\left\langle\frac{\nabla\rho_K(u)}{\rho_K(u)},v\right\rangle,
	\]
	and hence $f(-u,-v)=f(u,v)$ almost everywhere by
	\eqref{fa:def}. The regularity and boundedness established
	in Section~\ref{sec:square} ensure that the remaining
	hypotheses of Lemma~\ref{lem:frame} are satisfied.
	
	Applying Lemma~\ref{lem:frame} and using \eqref{mean:one}
	and \eqref{square:identity}, we obtain
	\begin{align*}
		0\geq J(F_{n-2}-1)
		&=J(F_{n-2})-2\int_{\mathcal V}F_{n-2}\,d\mu+1\\
		&=\int_{\mathcal I}h_{K\cap E}(u)^{2(n-2)}\,d\nu(E,u)-1\\
		&=\int_{\mathcal I}
		\big(h_{K\cap E}(u)^{n-2}-1\big)^2\,d\nu(E,u)
		\geq 0.
	\end{align*}
	
It follows from \eqref{flag:disintegration} and the
continuity of $h_{K\cap E}$ on $S(E)$ that
$h_{K\cap E}\equiv1$ for almost every $E$. Hence
$K\cap E=B_2^n\cap E$ for almost every $E$.
Since such planes are dense in $\Gr_2(\R^n)$ and
$\rho_K$ is continuous, this equality holds for every $E$.
Therefore $K=B_2^n$, and rescaling completes the proof.
\end{proof}

\subsection*{AI Declaration} A.~Zvavitch thanks OpenAI for providing him with free access
to ChatGPT for Academic Researchers during the revision of
this paper. The authors used ChatGPT to explore possible proof strategies,
develop the proofs, test their ideas, check their mathematical
arguments, and improve the exposition.


\begin{thebibliography}{99}

\bibitem{AJ} J. Auneau and E. B. Vedel Jensen,
\emph{Expressing intrinsic volumes as rotational integrals},
Adv. in Appl. Math. \textbf{45} (2010), no.~1, 1--11.



\bibitem{CO05} L. M. Cruz-Orive,
\emph{A new stereological principle for test lines in three-dimensional space},
J. Microsc. \textbf{219} (2005), 18--28.

\bibitem{CO11} L. M. Cruz-Orive,
\emph{Flowers and wedges for the stereology of particles},
J. Microsc. \textbf{243} (2011), 86--102.

\bibitem{DX} F. Dai and Y. Xu,
\emph{Approximation Theory and Harmonic Analysis on Spheres and Balls},
Springer Monographs in Mathematics, Springer, New York, 2013.


\bibitem{DJ} J. Dvo\v r\'ak and E. B. Vedel Jensen,
\emph{On semiautomatic estimation of surface area},
J. Microsc. \textbf{250} (2013), no.~2, 142--157.


\bibitem{Ga} R. J. Gardner, \emph{Geometric Tomography},
2nd ed., Encyclopedia of Mathematics and its Applications, vol.~58,
Cambridge University Press, Cambridge, 2006, Problem~7.6, p.~289.

\bibitem{GaU} R. J. Gardner, \emph{Geometric Tomography, second
edition. Corrections and update}, version~3.0, September~14, 2026.



\bibitem{GW} P. Goodey and W. Weil, \emph{Centrally symmetric convex bodies and the spherical Radon transform}, J. Differential Geom. \textbf{35} (1992), 675--688.

\bibitem{Groemer} H. Groemer,
\emph{Geometric Applications of Fourier Series and Spherical Harmonics},
Encyclopedia of Mathematics and its Applications, vol.~61,
Cambridge University Press, Cambridge, 1996.



\bibitem{GCN} X. Gual-Arnau, L. M. Cruz-Orive and
J. J. Nu\~no-Ballesteros,
\emph{A new rotational integral formula for intrinsic volumes in space forms},
Adv. in Appl. Math. \textbf{44} (2010), no.~3, 298--308.

\bibitem{HRRZ} R. Howard, D. Ryabogin, A. Rusu and A. Zvavitch, \emph{Determining symmetric convex bodies by the perimeters of their central sections}, abstract, AMS Special Session on Convex Sets, Hoboken, April 14--15, 2007, p.~4. 

\bibitem{HNRZ} R. Howard, F. Nazarov, D. Ryabogin and A. Zvavitch,
\emph{Determining starlike bodies by the perimeters of their central
sections}, preprint. 



\bibitem{MMR} E. Milman, V. Milman and L. Rotem,
\emph{Reciprocals and flowers in convexity}, in \emph{Geometric Aspects
of Functional Analysis}, Lecture Notes in Math., vol.~2266, Springer,
2020, 199--227.



\bibitem{RTYZexamples} D. Ryabogin, K. Tatarko, V. Yaskin and A. Zvavitch,
\emph{Counterexamples to uniqueness from the surface areas of central sections}, manuscript.

\bibitem{RY} D. Ryabogin and V. Yaskin, \emph{On counterexamples
in questions of unique determination of convex bodies}, Proc. Amer.
Math. Soc. \textbf{141} (2013), no.~8, 2869--2874.


\bibitem{Ru} A. Rusu, \emph{Determining Starlike Bodies by Their
Curvature Integrals}, Ph.D. thesis, University of South Carolina, 2008.


\bibitem{Sch} R. Schneider, \emph{Convex Bodies: The
Brunn--Minkowski Theory}, 2nd expanded ed., Encyclopedia of Mathematics
and its Applications, vol.~151, Cambridge University Press, Cambridge,
2014.


\bibitem{SW} R. Schneider and W. Weil, \emph{Stochastic and
Integral Geometry}, Probability and Its Applications, Springer, Berlin,
2008.


\bibitem{TK} \'{O}. Th\'orisd\'ottir and M. Kiderlen,
\emph{The invariator principle in convex geometry}, Adv. in Appl.
Math. \textbf{58} (2014), 63--87.



\bibitem{JR} E. B. Vedel Jensen and A. Rasmusson,
\emph{Rotational integral geometry and local stereology---with a view to
image analysis}, in \emph{Stochastic Geometry, Spatial Statistics and
Random Fields}, Lecture Notes in Math., vol.~2120, Springer, 2014,
233--255.

\bibitem{Ya} V. Yaskin, \emph{On perimeters of sections of convex
polytopes}, J. Math. Anal. Appl. \textbf{371} (2010), no.~2, 447--453.
\end{thebibliography}
\end{document}